\documentclass[11pt,reqno]{amsart}
\usepackage[letterpaper,left=1.06in,right=1.06in,top=.90in,bottom=.90in]{geometry}
\usepackage[T1]{fontenc}
\usepackage{lmodern,microtype}
\usepackage{amsmath,amssymb,amsthm,mathtools}
\usepackage{mathrsfs}
\usepackage[colorlinks=true,linkcolor=blue,citecolor=blue,urlcolor=blue]{hyperref}
\allowdisplaybreaks[2]
\numberwithin{equation}{section}
\newtheorem{theorem}{Theorem}[section]
\newtheorem{proposition}[theorem]{Proposition}
\newtheorem{lemma}[theorem]{Lemma}
\newtheorem{corollary}[theorem]{Corollary}
\theoremstyle{definition}
\newtheorem{example}[theorem]{Example}
\newtheorem{definition}[theorem]{Definition}
\theoremstyle{remark}
\newtheorem{remark}[theorem]{Remark}
\newcommand{\R}{\mathbb R}
\newcommand{\C}{\mathbb C}
\newcommand{\U}{\mathrm U}
\newcommand{\SU}{\mathrm{SU}}
\newcommand{\SO}{\mathrm{SO}}
\newcommand{\SL}{\mathrm{SL}}
\newcommand{\GL}{\mathrm{GL}}
\newcommand{\diag}{\operatorname{diag}}
\newcommand{\tr}{\operatorname{tr}}
\newcommand{\rank}{\operatorname{rank}}
\newcommand{\relint}{\operatorname{relint}}
\newcommand{\conv}{\operatorname{conv}}
\newcommand{\Ad}{\operatorname{Ad}}

\newcommand{\cP}{\mathcal P}
\newcommand{\cH}{\mathcal H}
\newcommand{\one}{\mathbf 1}
\newcommand{\norm}[1]{\lVert #1\rVert}
\newcommand{\ip}[2]{\langle #1,#2\rangle}
\title{Path Lifting for the Schur--Horn Map}
\author{Tin-Yau Tam}
\address{Department of Mathematics and Statistics, University of Nevada, Reno, Reno, NV 89557-0084, USA}
\email{ttam@unr.edu}
\date{Revised November 29, 2026 (second revision)}
\dedicatory{Dedicated to Professor Yik-Hoi Au-Yeung, my Ph.D. supervisor,
who inspired this work more than four decades ago.}
\begin{document}
\begin{abstract}
Motivated by a question of Yik-Hoi Au-Yeung, we study path lifting
for the Schur--Horn map with prescribed endpoints. For any continuous
semialgebraic path of diagonals majorized by the eigenvalue vector of
a real diagonal matrix $\Lambda$, we prove the existence of a continuous
semialgebraic unitary lift $U(t)$ with prescribed unitary endpoints and
with the given path as $\diag(U(t)\Lambda U(t)^*)$. In particular,
line segments admit lifts with their affine parametrization. We give
a quantitative matrix proof of openness: near any prescribed unitary
representative, the distance to a nearby diagonal fiber is bounded by
a constant times the square root of the diagonal displacement.
We recover Westwick's convexity theorem for the $c$-numerical range from
continuous lifting. We characterize regular points and critical values
in terms of the block structure of Hermitian matrices, and prove smooth
lifting over regular values. A $3\times3$ example establishes the
optimality of the square-root exponent, even at a relative-interior
diagonal, and rules out Lipschitz lifting from a prescribed initial
matrix. We obtain analogous
continuous and smooth lifting results in QR coordinates. Finally, we
extend the lifting results to compact coadjoint orbits and to the
Iwasawa projection for connected complex semisimple Lie groups.
\end{abstract}
\maketitle

\section{Introduction}
\label{sec:introduction}
The Schur--Horn theorem \cite{Schur1923,Horn1954,HornJohnson2013}
characterizes the diagonals of Hermitian matrices with prescribed
eigenvalues. In this paper, we consider lifts of diagonal paths when the
unitary representatives at both endpoints are fixed.
Write $M_n(\mathbb F)$ for the $n\times n$ matrices over
$\mathbb F$, where $\mathbb F=\R$ or $\C$. Denote the unitary group, special unitary group, and the special orthogonal group by
$\U(n)$, $\SU(n)$ and $\SO(n)$, respectively.

Fix $\lambda=(\lambda_1,\ldots,\lambda_n)\in\R^n$ with
$\lambda_1\ge\cdots\ge\lambda_n$ and set
$\Lambda=\diag(\lambda_1,\ldots,\lambda_n)$. By the spectral
theorem, the matrices $U\Lambda U^*$, with $U\in\U(n)$, are
precisely the Hermitian matrices with eigenvalues $\lambda$.
They form the \emph{unitary orbit} of $\Lambda$.  The Schur--Horn map is
\begin{equation}\label{eq:mu}
 \mu_\lambda:\U(n)\to \cH_\lambda,\qquad
 \mu_\lambda(U)=\diag(U\Lambda U^*),
\end{equation}
where
\[
 \cH_\lambda=\left\{d\in\R^n:\sum_{i=1}^n d_i=\sum_{i=1}^n\lambda_i\right\}.
\]
The Schur--Horn theorem states that
\begin{equation}\label{eq:SH}
 \mu_\lambda(\U(n))=\{d\in\R^n:d\prec\lambda\}=\cP_\lambda,
\end{equation}
where $\prec$ denotes the majorization relation
\cite{MarshallOlkinArnold2011}.
By Rado's theorem \cite{MarshallOlkinArnold2011},
\[
\cP_\lambda=\conv(S_n\cdot\lambda)
  =\conv\{(\lambda_{\sigma(1)},\ldots,\lambda_{\sigma(n)}):
             \sigma\in S_n\},
 \]
 where we write $\conv$ for convex hull, and $S_n$ denotes the symmetric group.
 If $d^\downarrow$ denotes the
decreasing rearrangement of $d$, then $d\prec\lambda$ means
\begin{equation}\label{eq:strict-major}
 \sum_{j=1}^k d_j^\downarrow\le\sum_{j=1}^k\lambda_j
 \quad(1\le k<n),\qquad
 \sum_{j=1}^n d_j=\sum_{j=1}^n\lambda_j .
\end{equation}
We call $\cP_\lambda$ the Schur--Horn permutahedron and write
$\relint(\cP_\lambda)$ for its interior in its affine hull.
If $\lambda$ is nonconstant, this affine hull is $\cH_\lambda$
and the relative interior is given by strict inequalities in
\eqref{eq:strict-major} for $1\le k<n$. If $\lambda$ is constant,
then $\cP_\lambda=\relint(\cP_\lambda)=\{\lambda\}$.

The same permutahedron is obtained by restricting $\mu_\lambda$
to either $\SU(n)$ or $\SO(n)$.

For $d\in\cP_\lambda$, the fiber $\mu_\lambda^{-1}(d)$ consists
of the unitary matrices that realize $d$. In the academic year
1982--83, when the author was a first-year graduate student at the
University of Hong Kong, his Ph.D. supervisor, Professor Yik-Hoi Au-Yeung,
posed the following continuous lifting question. He also explained how
an affirmative answer would yield another proof of Westwick's convexity
theorem for the $c$-numerical range.

Given $U_0,U_1\in\U(n)$, does there exist a continuous path
$U:[0,1]\to\U(n)$ with
\begin{equation}\label{eq:affine-question}
 \begin{gathered}
  U(0)=U_0,\qquad U(1)=U_1,\\
  \mu_\lambda(U(t))=(1-t)\mu_\lambda(U_0)+t\mu_\lambda(U_1),
  \qquad 0\le t\le1.
 \end{gathered}
\end{equation}
We answer this question affirmatively, even for arbitrary continuous
semialgebraic paths of diagonals and prescribed endpoints over them.
Semialgebraic paths are defined in Section~\ref{sec:lifting}. A matrix proof of openness of the Schur--Horn map, together with known
connectedness of its fibers, allows us to apply the selection theorem
of Czapla and Paw\l{}ucki. The matrix proof also yields a quantitative
estimate: for a fixed $U_0$ and nearby $d\in\cP_\lambda$,
\[
 \operatorname{dist}_{\mathrm F}(U_0,\mu_\lambda^{-1}(d))
 \le C\norm{d-\mu_\lambda(U_0)}_2^{1/2}.
\]
The exponent $1/2$ is optimal in general, even when the initial
diagonal belongs to the relative interior. This estimate concerns
distance to an individual fiber, not the existence of a globally
$1/2$-H\"older lift.

On the Hermitian orbit, Bjorndahl and Karshon
\cite[Definition~7, Theorem~15, and Proposition~29]{BjorndahlKarshon2010}
obtain paths joining prescribed endpoints whose diagonals
traverse the segment weakly monotonically. The orbit path lifts
to $\U(n)$ through the bundle $U\mapsto U\Lambda U^*$. Right
multiplication by a path in the connected stabilizer of
$\Lambda$ adjusts the final unitary matrix without changing
the orbit path. A weakly monotone traversal may contain intervals on
which the diagonal is constant, and reparametrizing it need not preserve
continuity of the lift and both endpoints. Our semialgebraic lift realizes
the prescribed diagonal at each $t$ in \eqref{eq:affine-question}.

The lifting theorem also yields Westwick's convexity theorem
for the $C$-numerical range
\[
W_C(A)=\{\tr(CUAU^*):U\in\U(n)\},
\]
 where $A$ is a complex
matrix and $C$ is Hermitian \cite{Westwick1975}. Every nonempty
inverse image of an affine line under the map $U\mapsto\tr(CUAU^*)$
is path connected because the line constraint reduces to a linear
condition on a Hermitian diagonal.

Sections~\ref{sec:lifting}--\ref{sec:qr} develop the results in
matrix form. Section~\ref{sec:lifting} proves quantitative openness
and continuous lifting, and
Section~\ref{sec:westwick} applies it to Westwick's theorem.
Section~\ref{sec:rank} characterizes regular points and critical values,
proves smooth lifting over regular values, and establishes sharpness
of the square-root estimate through an obstruction to Lipschitz lifting. Section~\ref{sec:qr} transfers these results to QR
coordinates using a theorem of Duistermaat. The final two sections
place the results in a broader geometric framework:
Section~\ref{sec:compact-lie} treats compact connected Lie groups and
Section~\ref{sec:nonlinear} treats the Iwasawa projection for connected
complex semisimple Lie groups.

\section{Continuous lifting for the Schur--Horn map}
\label{sec:lifting}
The connectedness of each fiber allows us to join any two
unitary matrices having the same diagonal image by a continuous
path within that fiber. Openness means that for every neighborhood of a
representative $U$, its image contains a neighborhood of
$\mu_\lambda(U)$ relative to the permutahedron. Thus nearby
diagonals can be realized close to the specified representative.
In the lifting argument, openness gives access to the
prescribed endpoints, and connectedness lets us join choices in
an intermediate fiber.

\begin{lemma}[Connected fibers and quantitative openness]\label{lem:fibers}
For every $d\in\cP_\lambda$, the fiber
$\mu_\lambda^{-1}(d)\subset\U(n)$ is path connected.
For each $U_0\in\U(n)$, put $d^0=\mu_\lambda(U_0)$. There exist
constants $C,\delta>0$ such that for every $d\in\cP_\lambda$ with
$\norm{d-d^0}_2<\delta$, there is a $U\in\U(n)$ satisfying
\begin{equation}\label{eq:sqrt-estimate}
 \mu_\lambda(U)=d,\qquad
 \norm{U-U_0}_{\mathrm F}\le C\norm{d-d^0}_2^{1/2}.
\end{equation}
In particular, $\mu_\lambda:\U(n)\to\cP_\lambda$ is open relative
to the subspace topology on $\cP_\lambda$. If $U_0\in\SU(n)$,
then $U$ can be chosen in $\SU(n)$, possibly with a larger constant $C$.
\end{lemma}
\begin{proof}
Markus and Tam \cite{MarkusTam2011} proved connectedness of the
unitary fibers. Since the equations $U^*U=I$ and
$\diag(U\Lambda U^*)=d$ are polynomial in the real and imaginary
entries of $U$, these fibers are semialgebraic. Connected
semialgebraic sets are path connected
\cite[Chapter~2]{BochnakCosteRoy1998}.

We prove the estimate using Schur--Horn, finite-dimensional convex
geometry and the implicit function theorem. Write
$\mathcal O_\Lambda=\{U\Lambda U^*:U\in\U(n)\}$ and fix
$A=U_0\Lambda U_0^*$. Set $d^0=\diag(A)$ and $h=\norm{d-d^0}_2$.
In the estimates below, constants may depend on $A$, $U_0$ and
$\Lambda$, but not on $d$ sufficiently close to $d^0$. The case $h=0$
is immediate, so we may assume $0<h<1$.

Partition the coordinate indices into sets $I_1,\ldots,I_r$,
the connected components of the graph with an edge $ij$ whenever
$i\ne j$ and $a_{ij}\ne0$. Then $A$ is block diagonal relative to
this partition. Choose a block diagonal unitary matrix $V$ such
that $A=VDV^*$, where $D=\diag(\alpha)$ and $\alpha$ is a
permutation of $\lambda$. Define the block-sum map
$L:\R^n\to\R^r$ by $(Lx)_j=\sum_{i\in I_j}x_i$.
In particular, $L\alpha=Ld^0$.

\emph{Step 1: realizing the desired block sums near $A$.}
We claim that for every $d$ sufficiently close to $d^0$ there is
$x\in\cP_\lambda$ such that
\[
 Lx=Ld,\qquad \norm{x-\alpha}_2=O(h).
\]
Indeed, $Q=L(\cP_\lambda)$ is a polytope and $b^0=L\alpha\in Q$.
In its affine hull write $Q$ using finitely many linear inequalities.
For each inequality strict at $b^0$, its slack remains positive
in some fixed closed ball about $b^0$. For each inequality active
at $b^0$, every ray from $b^0$ through a point of $Q$ satisfies that
inequality. Consequently there is $\eta>0$ such that whenever
$b\in Q$ and $0<\norm{b-b^0}_2<\eta$, the point
$b^0+\eta(b-b^0)/\norm{b-b^0}_2$ belongs to $Q$.
Take $b=Ld$. If $b=b^0$, put $x=\alpha$. Otherwise choose
$y\in\cP_\lambda$ projecting to the latter point and set
\[
 x=(1-\tau)\alpha+\tau y,\qquad
 \tau=\norm{Ld-b^0}_2/\eta.
\]
For $h$ sufficiently small, $0\le\tau<1$ and $Lx=Ld$.
Since $\cP_\lambda$ is bounded,
$\norm{x-\alpha}_2\le\tau\operatorname{diam}(\cP_\lambda)=O(h)$.
By the Schur--Horn theorem choose $C_d\in\mathcal O_\Lambda$
with diagonal $x$. The Frobenius norm identity
\[
 \norm{C_d-D}_{\mathrm F}^2
 =2\sum_i\alpha_i(\alpha_i-x_i)
 \le 2\norm{\alpha}_2\norm{x-\alpha}_2=O(h)
\]
shows that $B_d=VC_dV^*$ satisfies
$\norm{B_d-A}_{\mathrm F}=O(h^{1/2})$. Since $V$ is block
diagonal, $L\diag(B_d)=Lx=Ld$.

\emph{Step 2: correcting the individual diagonal entries.}
Let $E=\ker L$ and let $P_E$ be the orthogonal projection onto $E$.
On the space of block diagonal skew-Hermitian matrices, the
derivative at zero of $Z\mapsto P_E\diag(e^Z A e^{-Z})$
in the direction $Z$ is $\diag([Z,A])\in E$.
For an edge $ij$ of the graph, choose $Z$ with
$z_{ij}=a_{ij}$, $z_{ji}=-\overline{a_{ij}}$, and all other entries
zero. Then
\[
 \diag([Z,A])=2|a_{ij}|^2(e_i-e_j),
\]
where $e_i$ denotes the $i$th standard coordinate vector.
Connectivity of each block implies that these differences span $E$.
Thus the derivative is onto $E$. Choose a real linear subspace
of block diagonal skew-Hermitian matrices on which it is an
isomorphism onto $E$. The implicit function theorem applied on that
subspace to
\[
 (Z,B,w)\longmapsto P_E\diag(e^Z B e^{-Z})-w
\]
at $(0,A,P_Ed^0)$ yields a smooth function $Z=Z(B,w)$ with
$Z(A,P_Ed^0)=0$ for $B$ Hermitian near $A$ and $w\in E$ near
$P_Ed^0$. Put $Z_d=Z(B_d,P_Ed)$. By local Lipschitz continuity
of this smooth function,
\[
 \norm{Z_d}_{\mathrm F}
 =O\bigl(\norm{B_d-A}_{\mathrm F}+\norm{d-d^0}_2\bigr)
 =O(h^{1/2}).
\]
If $E=\{0\}$, take $Z_d=0$ instead. Block diagonal conjugation
preserves every block trace, so $A_d=e^{Z_d}B_de^{-Z_d}$ satisfies
$L\diag(A_d)=Ld$. By construction $P_E\diag(A_d)=P_Ed$ as well.
Thus $\diag(A_d)=d$. Smoothness of conjugation near $(0,A)$ gives
\[
 \norm{A_d-A}_{\mathrm F}
 =O\bigl(\norm{Z_d}_{\mathrm F}+\norm{B_d-A}_{\mathrm F}\bigr)
 =O(h^{1/2}).
\]

\emph{Step 3: lifting back to the unitary group.}
The orbit map $\pi(U)=U\Lambda U^*$ is a smooth submersion onto
$\mathcal O_\Lambda$, since this orbit is the homogeneous space
of $\U(n)$ by the stabilizer of $\Lambda$. It therefore admits
a smooth local section $\sigma$ near $A$ with $\sigma(A)=U_0$.
In local coordinates on the embedded orbit, $\sigma$ is locally
Lipschitz with respect to the ambient Frobenius distance.
Taking $U=\sigma(A_d)$ proves \eqref{eq:sqrt-estimate}.
This estimate implies openness by applying it at every $U_0$ in an
open subset of $\U(n)$.
If $U_0\in\SU(n)$, replace $U$ by
$U\diag(\overline{\det U},1,\ldots,1)$. This smooth map fixes $U_0$,
preserves $U\Lambda U^*$, and is locally Lipschitz, giving the
same estimate with a possibly larger constant.
\end{proof}

The exponent $1/2$ in \eqref{eq:sqrt-estimate} is optimal in general;
see Example~\ref{ex:counterexample}. The estimate is pointwise in the
target diagonal: it does not assert the existence of a single
H\"older continuous choice of representatives on a neighborhood.

We recall the terminology needed for the next lemma.

\begin{definition}[Semialgebraic sets and maps]
A subset of $\R^N$ is \emph{semialgebraic} if it is a finite union
of sets defined by finitely many polynomial equations and strict
polynomial inequalities in real coordinates.  A map between
semialgebraic sets is \emph{semialgebraic} if its graph is
semialgebraic.  A semialgebraic path is a continuous map from a
real interval whose graph is semialgebraic.  For example, write a complex matrix as $U=A+iB$ with
$A,B\in M_n(\R)$. The equation $U^*U=I$ is equivalent to
\[
 A^{\top}A+B^{\top}B=I,\qquad A^{\top}B-B^{\top}A=0.
\]
These are polynomial equations in the real entries of $A$ and
$B$. Thus $\U(n)$ is a real algebraic, hence semialgebraic,
subset of $\R^{2n^2}$. Adding $\det U=1$, equivalently
$\operatorname{Re}\det(A+iB)=1$ and
$\operatorname{Im}\det(A+iB)=0$, shows the same for $\SU(n)$.
\end{definition}

\begin{lemma}[Endpoint lifting for open semialgebraic maps]
\label{lem:semialg-lift}
Let $M$ be a semialgebraic set, let
$P\subseteq\R^N$ be a semialgebraic set equipped with the
subspace topology, and let $f:M\to P$ be a continuous, open,
surjective semialgebraic map.
Suppose every fiber is connected. Let $\beta:[0,1]\to P$ be a
continuous semialgebraic path and let $x_j\in f^{-1}(\beta(j))$
for $j=0,1$. Then there is a continuous semialgebraic path
$x:[0,1]\to M$ such that
\[
 x(0)=x_0,\qquad x(1)=x_1,\qquad f(x(t))=\beta(t).
\]
\end{lemma}
\begin{proof}
Set $F(t)=f^{-1}(\beta(t))$. The graph of $F$ is
semialgebraic because $f$ and $\beta$ are semialgebraic.
The values are nonempty and connected, hence definably connected
in the semialgebraic structure on $\R$. For any relatively
open $V\subset M$, the set of $t$ with
$F(t)\cap V\ne\varnothing$ is $\beta^{-1}(f(V))$. It is open
because $f$ is open and $\beta$ is continuous. Thus $F$ is
lower semicontinuous.

In its semialgebraic interval case, the one-dimensional
definable selection theorem of Czapla and Paw\l{}ucki
\cite[Theorem~1.1]{CzaplaPawlucki2017} states that a lower
semicontinuous set-valued map on $[0,1]$ with semialgebraic
graph and nonempty connected values admits a continuous
semialgebraic selection extending any continuous semialgebraic
selection on a closed semialgebraic subset of $[0,1]$.
Apply the theorem to $F$ with the selection $j\mapsto x_j$
on $\{0,1\}$.
\end{proof}

\begin{theorem}[Continuous lifting with prescribed unitary endpoints]
\label{thm:continuous-lift}
Let $\Lambda=\diag(\lambda_1,\ldots,\lambda_n)$ be real and let
$d:[0,1]\to\cP_\lambda$ be a continuous semialgebraic path.
For any $U_0,U_1\in\U(n)$ with $\mu_\lambda(U_j)=d(j)$ for $j=0,1$,
there exists a continuous semialgebraic path $U:[0,1]\to\U(n)$ with
\[
 U(0)=U_0,\qquad U(1)=U_1,\qquad \mu_\lambda(U(t))=d(t).
\]
If the prescribed endpoints lie in $\SU(n)$, the entire lifted
path can be chosen in $\SU(n)$.
\end{theorem}
\begin{proof}
Apply Lemma~\ref{lem:semialg-lift} to $\mu_\lambda$ and $d$,
using Lemma~\ref{lem:fibers} for openness and connectedness.
The map $\mu_\lambda$ is polynomial in real coordinates, so all
hypotheses of the selection lemma are satisfied.

If $U_0,U_1\in\SU(n)$, first take such a path in $\U(n)$
and replace it by
\[
 \widetilde U(t)=U(t)\diag(\overline{\det U(t)},1,\ldots,1).
\]
This semialgebraic correction preserves both endpoints and the
entire orbit matrix $U(t)\Lambda U(t)^*$, since the diagonal factor
commutes with $\Lambda$. It also makes $\det\widetilde U(t)=1$.
\end{proof}

\begin{corollary}[Au-Yeung's lifting question]\label{cor:au-yeung}
For any $U_0,U_1\in\U(n)$, there is a continuous semialgebraic
path $U(t)$ joining them and satisfying
\begin{equation}\label{eq:affine-lift}
 \diag(U(t)\Lambda U(t)^*)
 =(1-t)\diag(U_0\Lambda U_0^*)
  +t\diag(U_1\Lambda U_1^*)\quad(0\le t\le1).
\end{equation}
The same assertion holds in $\SU(n)$.
\end{corollary}
\begin{proof}
The affine segment, including a constant segment, is a semialgebraic
path in the convex set $\cP_\lambda$. Apply
Theorem~\ref{thm:continuous-lift}.
\end{proof}

\begin{example}[Disconnected fibers for $\SO(2)$]
\label{ex:SO2}
The image in the Schur--Horn theorem is still convex if
$\U(2)$ is replaced by $\SO(2)$.  However, the conclusion of
Corollary~\ref{cor:au-yeung} need not hold.  Take
\[
 \Lambda=\begin{pmatrix}1&0\\0&-1\end{pmatrix},\qquad
 R(\theta)=\begin{pmatrix}
 \cos\theta&-\sin\theta\\
 \sin\theta&\cos\theta
 \end{pmatrix}\in\SO(2).
\]
Then
\[
 \diag\bigl(R(\theta)\Lambda R(\theta)^{\top}\bigr)
       =(\cos2\theta,-\cos2\theta).
\]
The image is the line segment
$L=\{(s,-s):-1\le s\le1\}$, but the fiber over $(0,0)$ is
\[
 \left\{R(\pi/4),R(3\pi/4),R(5\pi/4),R(7\pi/4)\right\}.
\]
In particular, put $R_0=R(\pi/4)$ and $R_1=R(3\pi/4)$.
They have the same diagonal image.  A lift of the constant
segment $(0,0)$ joining $R_0$ to $R_1$ would have to lie
entirely in this four-point fiber, which is impossible for
a continuous path.  In fact, every interior fiber consists
of four points.  Thus convexity of the image $L$ does not imply
continuous lifting with arbitrary prescribed endpoints.
The same obstruction occurs for $\SO(n)$ in every dimension
$n\ge2$. Indeed, take $\Lambda=\diag(\lambda_1,\ldots,\lambda_n)$
with distinct eigenvalues,
\[
Q_0=I,\quad
Q_1=\diag(-1,-1,1,\ldots,1)\in\SO(n).
\]
Both have diagonal image $\lambda$, a vertex of the
Schur--Horn permutahedron. If $A=Q\Lambda Q^{\top}=(a_{ij})$
has diagonal $\lambda$, then orthogonal invariance of the
Frobenius norm gives
\[
 \sum_{i\ne j}|a_{ij}|^2
 =\norm{A}_{\mathrm F}^2-\sum_i\lambda_i^2
 =\norm{\Lambda}_{\mathrm F}^2-\sum_i\lambda_i^2=0.
\]
Thus $A=\Lambda$ and $Q$ commutes with $\Lambda$. Since the
eigenvalues of $\Lambda$ are distinct, $Q$ is diagonal.
Consequently the fiber over $\lambda$ consists of the
finitely many diagonal sign matrices of determinant one,
so no continuous lift of the constant diagonal segment
can join $Q_0$ to $Q_1$. This failure of prescribed-endpoint
lifting is distinct from the question of convexity of real
joint numerical ranges. Compare Brickman's two-dimensional
nonconvexity example \cite[Remark~1]{Brickman1961} and the
higher-dimensional convexity results of Au-Yeung and Tsing
\cite[Theorem~3]{AuYeungTsing1984}.
\end{example}

\begin{remark}[Continuous versus differentiable lifting]
\label{rem:continuous-not-smooth}
Theorem~\ref{thm:continuous-lift} applies to the affine
segment in Example~\ref{ex:counterexample}, including its
specified initial unitary representative.  That example shows
that no such lift can be differentiable at the initial point.
Example~\ref{ex:SO2} shows that disconnected fibers can
prevent even continuous lifting for $\SO(2)$.
\end{remark}

\section{An application to Westwick's convexity theorem}
\label{sec:westwick}
The Schur--Horn theorem concerns the diagonal projection of a
Hermitian unitary orbit, while Westwick's theorem concerns the
image of a complex linear functional on the unitary orbit of an
arbitrary complex matrix.  The lifting theorem gives the following connection.

Let $A\in M_n(\C)$ and let $C\in M_n(\C)$ be Hermitian.
By unitary diagonalization of $C$, we may assume
$C=\diag(c_1,\ldots,c_n)$ with $c\in\R^n$.
The corresponding $c$-numerical range (with real weight vector $c$) is
\[
 W_c(A)=\{\tr(CU^*AU):U\in\U(n)\}
       =\{\tr(CUAU^*):U\in\U(n)\}.
\]
Westwick proved that $W_c(A)$ is convex \cite{Westwick1975}.
Poon \cite{Poon1980} gave another proof.
Markus and
Tam \cite{MarkusTam2011} used connectedness of the fibers to give
a proof.
The following consequence of Theorem~\ref{thm:continuous-lift}
shows directly why a lifting theorem is stronger than a mere
convex-image assertion.

\begin{proposition}[Path connectedness of scalar fibers]
\label{prop:scalar-fibers}
Let $B,C\in M_n(\C)$ be Hermitian. Every nonempty fiber of the
real-valued map $U\mapsto\tr(CUBU^*)$ on $\U(n)$ is
semialgebraically path connected.
\end{proposition}
\begin{proof}
By a unitary change of coordinates, take $C=\diag(c_1,\ldots,c_n)$.
Write $B=Q\Lambda Q^*$ with $Q$ unitary and $\Lambda$ real
diagonal. Then $\tr(CUBU^*)=\ip{c}{\mu_\lambda(UQ)}$.
If $U_0,U_1$ lie in the same scalar fiber, apply
Corollary~\ref{cor:au-yeung} to $U_0Q$ and $U_1Q$ to obtain
a semialgebraic path $V(t)$ with affine diagonal image. Since
$\ip{c}{\mu_\lambda(V(t))}$ has the same value at both endpoints,
it is constant. Thus $V(t)Q^*$ joins $U_0$ and $U_1$ in the
given fiber.
\end{proof}

Markus and Tam \cite{MarkusTam2011} proved connectedness for
these scalar fibers. Since the fibers are semialgebraic,
their result also gives semialgebraic path connectedness.

\begin{theorem}[Westwick \cite{Westwick1975}]
\label{thm:westwick}
For every $A\in M_n(\C)$ and $c\in\R^n$, the set $W_c(A)$ is
compact and convex in $\C$.
\end{theorem}
\begin{proof}
Let $L$ be any line in the complex plane. Write it as
$L=\{z\in\C:\operatorname{Im}(e^{-i\theta}z)=a\}$ and set
$B=(e^{-i\theta}A-e^{i\theta}A^*)/(2i)$, which is Hermitian.
With $\varphi_{A,c}(U)=\tr(CUAU^*)$, we have
\[
 \operatorname{Im}(e^{-i\theta}\varphi_{A,c}(U))=\tr(CUBU^*).
\]
Thus $\varphi_{A,c}^{-1}(L)$ is a scalar fiber as in
Proposition~\ref{prop:scalar-fibers}. Its image
$W_c(A)\cap L$ is connected whenever it is nonempty, so it is
an interval. This holds for every line, which gives convexity.
Compactness follows because $\U(n)$ is compact.
\end{proof}

\section{Smooth lifting and critical values of the Schur--Horn map}
\label{sec:rank}
\subsection{Regular points and critical values}
Throughout this section suppose $\lambda$ is nonconstant. A point $U$
is regular if $D\mu_\lambda|_U$ maps onto the zero-sum tangent space of
$\cH_\lambda$; otherwise it is critical. A value $d\in\cP_\lambda$
is regular if every point in its fiber is regular; otherwise it is
critical. These notions distinguish a property of a particular
unitary representative from a property of its entire fiber.

For $A=(a_{ij})=U\Lambda U^*$, let $\Gamma_A$ be the graph on
$\{1,\ldots,n\}$ with an edge $\{i,j\}$ whenever $i<j$ and
$a_{ij}\ne0$, and let $c(\Gamma_A)$ be the number of connected
components, including isolated vertices.
\begin{proposition}[Differential rank and block structure]
\label{prop:rank}
For every $U\in\U(n)$ and $A=U\Lambda U^*$, let
$I_1,\ldots,I_r$ be the connected components of $\Gamma_A$. Then
\begin{equation}\label{eq:diff-image}
 \operatorname{im}D\mu_\lambda|_U
 =\left\{x\in\R^n:\sum_{i\in I_j}x_i=0,\ 1\le j\le r\right\}.
\end{equation}
In particular,
\begin{equation}\label{eq:rank}
 \rank D\mu_\lambda|_U=n-c(\Gamma_A).
\end{equation}
In particular, $U$ is regular if and only if $\Gamma_A$ is connected,
and is critical if and only if $A$ can be put in block diagonal form
with at least two nonempty blocks by a simultaneous permutation of
rows and columns.
\end{proposition}
\begin{proof}
Varying $U$
along $e^{sB}U$, with $B$ skew-Hermitian, gives the derivative
$\diag(BA-AB)$. The pair $b_{ij},b_{ji}=-\overline{b_{ij}}$
contributes $2\operatorname{Re}(b_{ij}\overline{a_{ij}})(e_i-e_j)$.
Thus the image of the differential is spanned by the
$e_i-e_j$ for which $i<j$ and $a_{ij}\ne0$. A real vector $x$ is orthogonal to the
image of the differential exactly when
$(x_i-x_j)a_{ij}=0$ for all $i,j$, or equivalently when
$\diag(x)$ commutes with $A$. These are precisely the vectors
that are constant on each connected component of $\Gamma_A$.
Taking the orthogonal complement gives \eqref{eq:diff-image},
and consequently
\[
 \rank D\mu_\lambda|_U=n-c(\Gamma_A),
\]
so $U$ is regular exactly when $\Gamma_A$ is connected.
If such an orthogonal vector $x$ is nonconstant,
grouping the indices by their values of $x_i$ puts $A$ in
block diagonal form after a simultaneous permutation of its
rows and columns. Conversely, any proper block gives such
an $x$ by taking $x_i=1$ on the block and $x_i=0$ elsewhere.
Hence $U$ is critical exactly when $A$ has a proper block
in this sense.
The same image and rank formulas hold for the restriction to $\SU(n)$,
since the skew-Hermitian matrices supported on an off-diagonal pair
are traceless.
\end{proof}

At a regular point, the submersion theorem provides a smooth local
section through that representative. Thus the exponent $1/2$ in
\eqref{eq:sqrt-estimate} can be replaced by $1$ at such a point.

For an index set $I$, write $d_I$ for the subvector indexed by $I$;
majorization of subvectors is understood after decreasing rearrangement.
\begin{proposition}[Critical values]\label{prop:critical-values}
A diagonal $d\in\cP_\lambda$ is a critical value if and only if there
exist nonempty proper index sets $I,J\subset\{1,\ldots,n\}$ with
$|I|=|J|$ such that
\begin{equation}\label{eq:block-major}
 d_I\prec\lambda_J,\qquad d_{I^c}\prec\lambda_{J^c}.
\end{equation}
In particular, the critical values lie in the finite union of proper
hyperplanes of $\cH_\lambda$ given by
\[
 \sum_{i\in I}d_i=\sum_{j\in J}\lambda_j,
 \qquad 0<|I|=|J|<n.
\]
\end{proposition}
\begin{proof}
If $d$ has a critical preimage, Proposition~\ref{prop:rank} gives a
proper block on $I$ whose eigenvalues are indexed by some $J$ of the
same cardinality. Apply Schur--Horn to this block and its complement.
Conversely, if \eqref{eq:block-major} holds, apply Schur--Horn separately
to construct Hermitian matrices on $I$ and $I^c$ with the prescribed
diagonals and eigenvalues. Their direct sum, placed on the corresponding
coordinate sets, lies in $\mathcal O_\Lambda$ and has diagonal $d$.
Its unitary representatives are critical by Proposition~\ref{prop:rank}.
The hyperplane condition follows by taking the trace of the first block.
\end{proof}
The critical-value set is therefore exactly the finite union
\begin{equation}\label{eq:critical-polytopes}
 \mathcal C_\lambda=
 \bigcup_{0<|I|=|J|<n}
 \left\{d\in\R^n:d_I\in\cP_{\lambda_J},\
                     d_{I^c}\in\cP_{\lambda_{J^c}}\right\}.
\end{equation}
Each member of the union is a product of two smaller Schur--Horn
permutahedra, embedded in the indicated coordinate sets. Its dimension
is at most $(|I|-1)+(n-|I|-1)=n-2$, with possibly smaller dimension
when a sublist is constant.
Compare the block description for real symmetric matrices in
\cite[Section~2]{LeiteRichaTomei1999} and the related analysis of
orthogonally decomposable frames in
\cite[Proposition~2.21]{NeedhamShonkwiler2022}.

\begin{corollary}[Criticality of the constant diagonal]\label{cor:barycenter}
Let $m=n^{-1}\sum_{j=1}^n\lambda_j$. The constant diagonal
$m\one$ is a critical value if and only if a nonempty
proper index set $J\subset\{1,\ldots,n\}$ satisfies
\[
 \frac{1}{|J|}\sum_{j\in J}\lambda_j=m.
\]
\end{corollary}
\begin{proof}
Necessity follows by taking the trace of a proper block as
above. Conversely, if the eigenvalues indexed by $J$ have
mean $m$, those indexed by its complement also have mean
$m$. Each list majorizes the constant list of the same
length with entry $m$. Apply the Schur--Horn theorem to each
list and take the direct sum of the resulting matrices.
This gives a critical preimage of $m\one$.
\end{proof}

For $n=3$, the criterion reduces to one eigenvalue equaling
$m$, since either $J$ or its complement is a singleton.
For a nonconstant spectrum this means the three eigenvalues are
in arithmetic progression, as in Example~\ref{ex:counterexample} below.
For the spectrum $(3,1,0)$, the constant diagonal
$(4/3,4/3,4/3)$ is a regular value.

The critical points form a closed subset of the compact group
$\U(n)$, so their image is closed. Since the critical values lie in
the finite union of proper hyperplanes described in
Proposition~\ref{prop:critical-values}, the regular values form an
open dense subset of $\relint(\cP_\lambda)$.

\subsection{Smooth lifting over regular values}
\begin{theorem}[Smooth lifting over regular values]
\label{thm:regular-lift}
Suppose $\lambda$ is nonconstant. Let
$d:[0,1]\to\relint(\cP_\lambda)$ be any smooth path consisting
entirely of regular values of $\mu_\lambda$. For any $U_0,U_1\in\U(n)$ with $\mu_\lambda(U_j)=d(j)$
for $j=0,1$, there is a smooth path $U:[0,1]\to\U(n)$ with
$U(j)=U_j$ and $\mu_\lambda(U(s))=d(s)$. If $U_0,U_1\in\SU(n)$,
the path can be chosen in $\SU(n)$.
\end{theorem}
\begin{proof}
We use a common argument for a smooth map $f$ from a compact
manifold without boundary into the affine hull of its image. Let $\mathcal R$ be the set of
regular values in the relative interior of its image. It is
relatively open there because the critical points form a closed
subset of the compact domain and their image is closed. The
restriction $f^{-1}(\mathcal R)\to\mathcal R$ is a surjective
submersion. It is proper because the inverse image of a compact
subset of $\mathcal R$ is closed in the original compact domain.
Ehresmann's theorem \cite{Ehresmann1951}
(see also \cite[Theorem~8.12, p.~84]{BrockerJanich1982}) makes
it a smooth fiber bundle. Its pullback along a smooth path $d(s)$
is the bundle of pairs $(s,x)$ with $f(x)=d(s)$. This bundle over
$[0,1]$ is smoothly trivial. In a trivialization, the two
prescribed endpoints correspond to $(0,x_0)$ and $(1,x_1)$ in
$[0,1]\times F$, where $F$ is a fiber of $f$. If $F$ is
connected, a smooth path in $F$ from $x_0$ to $x_1$ gives a
smooth lift with the prescribed endpoints and parameter.

Apply this argument to $f=\mu_\lambda$, with connected fibers
by Lemma~\ref{lem:fibers}. For endpoints in $\SU(n)$, use the
smooth determinant correction from
Theorem~\ref{thm:continuous-lift}.
\end{proof}

In particular, take
$d(t)=(1-t)\mu_\lambda(U_0)+t\mu_\lambda(U_1)$.
If every point of the segment is a regular value,
Theorem~\ref{thm:regular-lift} gives a smooth lift joining
$U_0$ to $U_1$ and realizing $d(t)$ for every $t\in[0,1]$.

\subsection{An obstruction to Lipschitz lifting}
The assumption of regular values cannot simply be replaced by the
assumption that the path stays in the relative interior.

\begin{example}[An interior segment with no Lipschitz lift from a prescribed initial matrix]
\label{ex:counterexample}
Let $\Lambda=\diag(3,2,1)$ and
\[
 A_0=\begin{pmatrix}2&1&0\\1&2&0\\0&0&2\end{pmatrix}
     =V\Lambda V^*
\]
for some $V\in\U(3)$, which may be chosen real. Since $e_3$
is an eigenvector of $A_0$ for the simple eigenvalue $2$, the
third row of $V$ has the form $(0,\zeta,0)$ with $|\zeta|=1$.
Fix $0<\varepsilon<1$ and prescribe
\begin{equation}\label{eq:badsegment}
 d(s)=(2+s\varepsilon,2,2-s\varepsilon),\qquad 0\le s\le1.
\end{equation}
This path transfers $s\varepsilon$ from the third diagonal
entry to the first. Its entries are in decreasing order,
their sum is $6$, and the first two partial sums satisfy
$2+s\varepsilon<3$ and $4+s\varepsilon<5$. Thus the entire
segment lies in $\relint(\cP_{(3,2,1)})$. The linear decrease
in the third entry will be realized through squared moduli
of entries that vanish at $s=0$. For any unitary lift
$U(s)=(u_{ij}(s))$ with $U(0)=V$, the third row has unit norm
and gives
\[
 2-s\varepsilon
 =3|u_{31}(s)|^2+2|u_{32}(s)|^2+|u_{33}(s)|^2
 =2+|u_{31}(s)|^2-|u_{33}(s)|^2 .
\]
Thus $|u_{33}(s)|^2\ge s\varepsilon$. Since the $(3,3)$ entry
of $V$ is zero and the Frobenius norm dominates the absolute
value of each entry, we have
\[
 \norm{U(s)-V}_{\mathrm F}\ge |u_{33}(s)|\ge\sqrt{s\varepsilon}.
\]
More generally, for every $\gamma>1/2$,
\[
 \frac{\norm{U(s)-V}_{\mathrm F}}{s^\gamma}
 \ge\sqrt{\varepsilon}\,s^{1/2-\gamma}\longrightarrow\infty
 \qquad(s\downarrow0).
\]
Thus no such lift is H\"older of exponent greater than $1/2$ at the
initial point; in particular it is neither Lipschitz nor differentiable
there. The bound holds for every representative over $d(s)$, regardless
of whether it belongs to a continuous path. Since
$\norm{d(s)-d(0)}_2=\sqrt{2}\,s\varepsilon$, it gives
\[
 \operatorname{dist}_{\mathrm F}(V,\mu_\lambda^{-1}(d(s)))
 \ge 2^{-1/4}\norm{d(s)-d(0)}_2^{1/2}.
\]
Together with Lemma~\ref{lem:fibers}, this proves that the exponent
$1/2$ in the local distance estimate is optimal in general, even at
a relative-interior diagonal. Theorem~\ref{thm:continuous-lift}
gives a continuous lift from $V$ to any prescribed unitary
matrix over $d(1)$.
\end{example}

In Example~\ref{ex:counterexample}, the starting diagonal
$d(0)=\diag A_0=(2,2,2)$ is a critical value. Its prescribed
preimage $V$ is critical because $A_0$ has a separate
$1\times1$ block on the third coordinate. In particular,
$\operatorname{im}D\mu_\lambda|_V=\R(e_1-e_2)$, whereas
$d'(0)=\varepsilon(e_1-e_3)$ lies outside this image.
This gives a differential explanation of the obstruction at $V$.

Every value $d(s)$ along the segment is also critical.
Put $a=s\varepsilon$. The matrix
\[
 \widetilde A_s=
 \begin{pmatrix}
  2+a&0&\sqrt{1-a^2}\\
  0&2&0\\
  \sqrt{1-a^2}&0&2-a
 \end{pmatrix}
\]
has eigenvalues $3,2,1$, diagonal $d(s)$, and a separate
$1\times1$ block on the second coordinate. Thus each $d(s)$
has a critical preimage. The regular-value hypothesis of
Theorem~\ref{thm:regular-lift} therefore fails throughout this
segment.

The fiber over a critical value can also contain regular
points. For example, with the spectrum $(3,2,1)$ the matrix
\[
 A_1=\begin{pmatrix}
 2&1/\sqrt{2}&0\\
 1/\sqrt{2}&2&1/\sqrt{2}\\
 0&1/\sqrt{2}&2
 \end{pmatrix}
\]
has eigenvalues $3,2,1$, diagonal $(2,2,2)$, and a connected
support graph. Thus a unitary representative of $A_1$ is
regular, and the submersion theorem gives a local smooth
lift of the segment in Example~\ref{ex:counterexample} from
that representative.

\section{Path lifting in QR factorization}
\label{sec:qr}
For an invertible real or complex matrix $M$, take its unique QR
factorization $M=QR$, with $Q$ orthogonal or unitary and $R$
upper triangular with $r_{ii}>0$. Define
\[
 H(M)=(\log r_{11},\ldots,\log r_{nn}).
\]
On determinant-one matrices this is the matrix form of the
Iwasawa projection discussed in Section~\ref{sec:nonlinear}. For a real diagonal matrix
$\Lambda=\diag(\lambda_1,\ldots,\lambda_n)$ put $\Sigma=e^\Lambda$.
When $\tr\Lambda=0$, the map $k\mapsto H(\Sigma k)$ on $\SO(n)$
or $\SU(n)$ is the matrix form of Kostant's nonlinear projection
\cite{Kostant1973}.

\begin{theorem}[Duistermaat in QR form {\cite[Theorem~1.1]{Duistermaat1984}}]
\label{thm:duistermaat}
Let $\Lambda$ be any real diagonal matrix. For each of the
groups $K=\U(n)$ and $K=\SO(n)$, there is a real-analytic
diffeomorphism $\Phi_\Lambda:K\to K$ such that
\begin{equation}\label{eq:conjugacy}
 H(\Sigma\Phi_\Lambda(k))=\diag(k^*\Lambda k)
 \qquad(k\in K).
\end{equation}
For $K=\U(n)$, the diffeomorphism can be chosen to preserve
determinants and restrict to a diffeomorphism of $\SU(n)$.
\end{theorem}
\begin{proof}
For scalar $\Lambda$, the identity map suffices. Otherwise, first
assume $\tr\Lambda=0$. Duistermaat compares $H(e^Y)$
with $\diag(Y)$ for traceless Hermitian or real symmetric
$Y$. Taking $Y=k^*\Lambda k$, we have
$H(e^Y)=H(k^*\Sigma k)=H(\Sigma k)$ because left multiplication
by an orthogonal or unitary matrix leaves $R$ unchanged.
More precisely, Duistermaat gives a real-analytic map $\Psi$ from
the traceless Hermitian (respectively real symmetric) matrices to
$K=\SU(n)$ (respectively $\SO(n)$) such that
\[
 \Phi_\Lambda(k)=k\Psi(k^*\Lambda k),\qquad
 H(e^{\Psi(Y)^*Y\Psi(Y)})=\diag(Y),
\]
and $\Phi_\Lambda$ is a diffeomorphism of $K$. Applying the second
identity to $Y=k^*\Lambda k$ and using left $K$-invariance of $H$
gives \eqref{eq:conjugacy} on these two groups.

To extend the complex identity to $\U(n)$, write $k=sD$,
where $D=\diag(\det k,1,\ldots,1)$ and $s=kD^*\in\SU(n)$.
These are real-analytic product coordinates. Extend the
diffeomorphism from $\SU(n)$ by sending $sD$ to
$\Phi_\Lambda(s)D$. If $M=QR$, then $MD=(QD)(D^*RD)$ is
its QR factorization, and $D^*RD$ has the same diagonal as
$R$. Thus $H(MD)=H(M)$, while diagonal conjugation by $D$
preserves $\diag(s^*\Lambda s)$. This proves the identity on
$\U(n)$ and gives the determinant assertion.

For general $\Lambda$, use the diffeomorphism for
$\Lambda-mI$, where $m=\tr\Lambda/n$. Multiplying a matrix by
$e^m$ multiplies the positive QR diagonal by $e^m$, so both
sides of \eqref{eq:conjugacy} increase by $m\one$.
\end{proof}

By \eqref{eq:conjugacy} and the Schur--Horn theorem, the image
of $k\mapsto H(\Sigma k)$ is $\cP_\lambda$ on either group.

\begin{corollary}[Continuous and smooth lifting in QR coordinates]
\label{cor:qr-lift}
Let $F_\Lambda(k)=H(e^\Lambda k)$ on $\U(n)$.
\begin{enumerate}
\item Every continuous semialgebraic path $d:[0,1]\to\cP_\lambda$
admits a continuous lift $k(t)$ with any prescribed endpoints
$k_j\in\U(n)$ satisfying $F_\Lambda(k_j)=d(j)$, $j=0,1$.
In particular, there is a continuous path between any $k_0,k_1$ with
\[
 H(e^\Lambda k(t))=(1-t)H(e^\Lambda k_0)+tH(e^\Lambda k_1).
\]
\item Every smooth path in $\relint(\cP_\lambda)$ consisting of
regular values of $F_\Lambda$ admits a smooth lift with both
endpoints prescribed. Regularity is relative to the affine hull
of $\cP_\lambda$.
\end{enumerate}
In both cases, endpoints in $\SU(n)$ can be joined by a lift in
$\SU(n)$.
\end{corollary}
\begin{proof}
By Theorem~\ref{thm:duistermaat}, the diffeomorphism
$U\mapsto\Phi_\Lambda(U^*)$ intertwines $\mu_\lambda$ and $F_\Lambda$.
Set $U_j=\Phi_\Lambda^{-1}(k_j)^*$ for $j=0,1$. Apply
Theorem~\ref{thm:continuous-lift} for part~(1). For part~(2),
the chain rule identifies the regular values of the two maps, so
apply Theorem~\ref{thm:regular-lift} when $\lambda$ is nonconstant.
When $\lambda$ is constant the image is a point and a smooth path
joining the prescribed endpoints exists by connectedness of the
unitary group (or special unitary group). In each case compose the
lift with $U\mapsto\Phi_\Lambda(U^*)$, which preserves $\SU(n)$.
We claim continuity, rather than semialgebraicity, of the lift in
part~(1), since the diffeomorphism is real analytic.
\end{proof}

On $\SO(n)$, the diffeomorphism in
Theorem~\ref{thm:duistermaat} also transfers the
disconnected-fiber obstruction of Example~\ref{ex:SO2}.
In particular, for $\Lambda=\diag(1,-1)$ it sends the four
points over $(0,0)$ for the diagonal map to the four points
over $(0,0)$ for the QR map. The value $(0,0)$ is regular
relative to the trace-zero line because the derivative of
$\cos 2\theta$ is nonzero at each of its four linear preimages
and the diffeomorphism preserves regularity. Thus even a constant path at a regular value of the QR map on
$\SO(2)$ can have prescribed endpoints that no continuous lift
can join.

\section{Path lifting for compact connected Lie groups}
\label{sec:compact-lie}
We now place the preceding matrix results in a more general setting.
On a Hermitian orbit, one projects a matrix onto its diagonal
subspace; on the unitary group, one chooses a unitary representative
of that matrix.
For a compact connected Lie group $G$, the diagonal subspace is
replaced by the Lie algebra of a maximal torus (a maximal connected compact
abelian subgroup). For a matrix
group, the adjoint action $\Ad(g)X$ is the conjugation
$g Xg^{-1}$. An invariant inner product identifies the
adjoint orbit with the corresponding coadjoint orbit, which is
the orbit for the dual action. The role of the block unitary
groups in Lemma~\ref{lem:fibers} is played by the stabilizer of
$X$, the subgroup that fixes $X$ under conjugation.

Tam \cite[Theorem~2.3]{Tam2002} extended Westwick's theorem
to compact connected Lie groups by proving convexity of
linear images of coadjoint orbits in $\R^2$.

\begin{theorem}[Prescribed-endpoint lifting for compact groups]
\label{thm:compact-lie}
Let $G$ be a compact connected Lie group with Lie algebra
$\mathfrak g$, and let $T\subset G$ be a maximal torus with Lie
algebra $\mathfrak t$. Choose an $\Ad(G)$-invariant inner
product on $\mathfrak g$, and let
$\operatorname{pr}_{\mathfrak t}:\mathfrak g\to\mathfrak t$
be orthogonal projection for this inner product.
For $X\in\mathfrak g$, define
\[
 \xi_X(g)=\operatorname{pr}_{\mathfrak t}\bigl(\Ad(g^{-1})X\bigr),
 \qquad g\in G.
\]
For any $g_0,g_1\in G$, there is a continuous path
$g:[0,1]\to G$ with $g(0)=g_0$, $g(1)=g_1$, and
\begin{equation}\label{eq:compact-lie-affine}
 \xi_X(g(t))=(1-t)\xi_X(g_0)+t\xi_X(g_1).
\end{equation}
In a faithful real algebraic matrix realization of $G$, the path
may be chosen semialgebraic. More generally, the same lifting
assertion holds for any continuous semialgebraic path in $\xi_X(G)$
with prescribed preimages of its endpoints.

These assertions also hold for the torus projection
$\mu_T(Y)=\operatorname{pr}_{\mathfrak t}Y$ on the orbit
$\mathcal O_X=\Ad(G)X$, with endpoints prescribed in $\mathcal O_X$.
\end{theorem}
\begin{proof}
Identify $\mathfrak g$ with $\mathfrak g^*$ by the chosen inner
product. The coadjoint orbit $\mathcal O_X=\Ad(G)X$ is a compact
connected symplectic manifold. For its $T$-action, the moment
map is $\mu_T(Y)=\operatorname{pr}_{\mathfrak t}Y$. This
follows from the $G$-moment map, which includes the orbit in
$\mathfrak g^*$. Restricting a functional to $\mathfrak t$
corresponds to orthogonal projection under the chosen inner
product. The torus moment-map convexity theorem gives a
convex image, connected fibers, and openness onto the image
\cite{Atiyah1982,GuilleminSternberg1982}; see also the convexity package in
\cite[Theorem~2.1]{KarshonTolman2020}.
For $X\in\mathfrak t$ the image is $\conv(W_G\cdot X)$, where
$W_G=N_G(T)/T$ is the Weyl group.

The map $\rho_X(g)=\Ad(g^{-1})X$ identifies the orbit
with $Z_G(X)\backslash G$, where
\[
Z_G(X)=\{h\in G:\Ad(h)X=X\}
\]
 is the centralizer of $X$
and $Z_G(X)\backslash G$ denotes the space of right cosets
$Z_G(X)g$, with $g\in G$. The map is open, since the
quotient projection is open, and its fibers are these cosets.
The centralizer $Z_G(X)$ of a Lie algebra element in a
compact connected Lie group is connected
\cite[Theorem~3.3.1(ii)]{DuistermaatKolk2000}. Indeed, $Z_G(X)$
is the centralizer of the torus $\overline{\{\exp(tX):t\in\R\}}$;
centralizers of tori in compact connected Lie groups are connected.
For $d\in \xi_X(G)$,
the restriction of $\rho_X$ to $\xi_X^{-1}(d)$ maps openly
onto $\mu_T^{-1}(d)$ and has connected fibers. If $\xi_X^{-1}(d)$
had a separation, its two relatively open pieces would have
disjoint, nonempty, relatively open images separating
$\mu_T^{-1}(d)$. Thus $\xi_X=\mu_T\circ\rho_X$ has connected
fibers and is open onto its image. Markus and Tam
\cite{MarkusTam2011} previously proved connectedness of
these group-level fibers.

Every compact Lie group admits a faithful realization as a
real algebraic matrix group
\cite[Chapter~III, \S\S7--8, pp.~149--153]{BrockerTomDieck1985}.
We may therefore regard $G$ as a real algebraic, hence
semialgebraic, subgroup of $\GL(N,\R)$. Its Lie algebra
$\mathfrak g$ is a linear subspace of $M_N(\R)$, and
\[
 \Ad(g^{-1})X=g^{-1}Xg.
\]
For fixed $X$, the entries of this expression are rational
functions of the entries of $g$, since
$g^{-1}=\operatorname{adj}(g)/\det g$ and
$\det g\ne0$ on $G$. The adjoint map is therefore
semialgebraic. The orthogonal projection
$\operatorname{pr}_{\mathfrak t}:\mathfrak g\to\mathfrak t$
is linear, hence semialgebraic, so their composition $\xi_X$
is semialgebraic. Both the orbit $\mathcal O_X$ and the image of $\xi_X$
are semialgebraic by projection of the graphs of the corresponding
maps onto their targets. Semialgebraicity of the base path in
$\mathfrak t$ is independent of the choice of linear coordinates. We have already shown that $\xi_X$ is
continuous, open onto its convex image, and has connected fibers. Thus all hypotheses of Lemma~\ref{lem:semialg-lift}
are satisfied. Applying that lemma to the given semialgebraic
base path gives the prescribed-endpoint lift. In particular,
the affine segment joining $\xi_X(g_0)$ and $\xi_X(g_1)$
lies in the convex image, and yields
\eqref{eq:compact-lie-affine}.

For prescribed orbit endpoints $Y_0,Y_1\in\mathcal O_X$, choose
$g_j\in G$ with $\rho_X(g_j)=Y_j$ for $j=0,1$. Since
$\xi_X=\mu_T\circ\rho_X$, the lifted path $g(t)$ gives
$Y(t)=\rho_X(g(t))$ with the required projection and endpoints.
The rational formula for $\rho_X$ shows that $Y(t)$ is
semialgebraic in the same matrix realization.
\end{proof}

\begin{remark}[The unitary and real orthogonal cases]
\label{rem:adjoint-isotropy}
For $G=\U(n)$ or $\SU(n)$, take $X=i\Lambda$ or
$X=i(\Lambda-\frac{\tr\Lambda}{n}I)$, respectively.
Use the invariant inner product
\[
 \ip{A}{B}=-\operatorname{Re}\tr(AB)
 \qquad(A,B\text{ skew-Hermitian}),
\]
so the torus projection takes the diagonal. Let $m=\tr(\Lambda)/n$
and let $\one=(1,\ldots,1)^{\top}\in\R^n$ be the all-ones vector.
Identifying diagonal matrices with their diagonal vectors, we have
\[
 \xi_{i\Lambda}(U^{-1})=i\mu_\lambda(U),\qquad
 \xi_{i(\Lambda-mI)}(U^{-1})
       =i\bigl(\mu_\lambda(U)-m\one\bigr),
\]
on $\U(n)$ and $\SU(n)$, respectively. Given the base path and
endpoints in Theorem~\ref{thm:continuous-lift}, use the indicated
change of coordinates and apply Theorem~\ref{thm:compact-lie}
with prescribed endpoints $U_0^{-1}$ and $U_1^{-1}$. Inverting the
resulting lift gives the corresponding matrix theorem.
For $G=\SO(n)$, Theorem~\ref{thm:compact-lie} concerns
skew-symmetric matrices and projection onto a maximal toral
subalgebra of $\mathfrak{so}(n)$. In particular, $\SO(2)$
is abelian, so its coadjoint projection $\xi_X$ is constant
and its nonempty fiber is the whole group.

\end{remark}

\subsection{Smooth lifting on compact coadjoint orbits}
In the setting just described, the torus
projection $\mu_T:\mathcal O_X\to\mathfrak t$ and the group
map $\xi_X=\mu_T\circ\rho_X$ have the same image. We take the
affine hull of that image as their codomain when defining
regular values. This allows, for example, the image to be a
single point when $X$ is central.

\begin{corollary}
\label{cor:compact-smooth}
Let $d:[0,1]\to\relint(\xi_X(G))$ be a smooth path of regular
values. For either $\mu_T$ or $\xi_X$, any prescribed preimages
of $d(0)$ and $d(1)$ can be joined by a smooth lift of $d$.
\end{corollary}
\begin{proof}
The orbit map $\rho_X:G\to\mathcal O_X$ is a surjective
submersion, so the chain rule shows that $\mu_T$ and $\xi_X$
have the same regular values. Both domains are compact and
both maps have connected fibers by the proof of
Theorem~\ref{thm:compact-lie}. Apply the bundle argument from
Theorem~\ref{thm:regular-lift} to either map.
\end{proof}

\section{Path lifting for complex semisimple Lie groups}
\label{sec:nonlinear}
The QR lifting results of Section~\ref{sec:qr} are instances of a
nonlinear lifting theorem for complex semisimple Lie groups. In an
Iwasawa decomposition $G=KAN$, the Iwasawa projection assigns to
$g=k\exp(H(g))n$ the vector $H(g)\in\mathfrak a$, the Lie algebra
of $A$. For $\SL(n,\C)$ with its usual compact factor $\SU(n)$,
$H$ is the logarithm of the positive diagonal in QR factorization.

For a connected complex semisimple Lie group, the Cartan
decomposition satisfies $\mathfrak p=i\mathfrak k$, where
$\mathfrak k$ is the Lie algebra of the maximal compact
subgroup $K$. Multiplication by $i$ identifies the adjoint
action of $K$ on $\mathfrak k$ with its action on $\mathfrak p$
and carries a maximal toral subalgebra $\mathfrak t\subseteq
\mathfrak k$ onto $\mathfrak a=i\mathfrak t$. Thus the linear
projection in Duistermaat's theorem is the compact-group
projection from Section~\ref{sec:compact-lie} under the identification $Y\mapsto iY$.

\begin{theorem}[Path lifting for complex semisimple groups]
\label{thm:complex-iwasawa}
Let $G=KAN$ be an Iwasawa decomposition of a connected complex
semisimple Lie group, with Iwasawa projection $H:G\to\mathfrak a$.
Fix $X\in\mathfrak a$ and set $F_X(k)=H(e^X k)$ for $k\in K$.
\begin{enumerate}
\item Every continuous semialgebraic path in $F_X(K)$ (in linear
coordinates on $\mathfrak a$) admits a continuous lift with both
endpoints prescribed. In particular, for any $k_0,k_1\in K$ there
is a continuous path $k(t)$ from $k_0$ to $k_1$ such that
\[
 F_X(k(t))=(1-t)F_X(k_0)+tF_X(k_1),\qquad 0\le t\le1.
\]
\item Every smooth path in $\relint(F_X(K))$ consisting of
regular values admits a smooth lift with both endpoints
prescribed. Regularity is taken relative to the affine
hull of $F_X(K)$.
\end{enumerate}
\end{theorem}
\begin{proof}
The Iwasawa product decomposition shows that $K$ is connected.
Let $B$ be the Killing form of $\mathfrak g$ viewed as a real
Lie algebra. Multiplication by $i$ identifies $-B$ on
$\mathfrak k$ with $B$ on $\mathfrak p$, since
$B(iY,iZ)=-B(Y,Z)$ for $Y,Z\in\mathfrak k$. Use $-B$ as the
invariant inner product on $\mathfrak k$ in Theorem~\ref{thm:compact-lie}.
Since $H$ is left $K$-invariant,
\[
 H(e^{\Ad(k^{-1})X})=H(k^{-1}e^X k)=H(e^X k)=F_X(k).
\]
A connected complex semisimple Lie group has finite center,
so Duistermaat's theorem \cite[Theorem~1.1]{Duistermaat1984}
applies to $G$ viewed as a real Lie group and gives a
real-analytic diffeomorphism $\Phi_X:K\to K$ satisfying
\[
 F_X(\Phi_X(k))
 =\operatorname{pr}_{\mathfrak a}\bigl(\Ad(k^{-1})X\bigr)
 =i\,\xi_{-iX}(k).
\]
Pull the prescribed endpoints back by $\Phi_X^{-1}$. Apply
Theorem~\ref{thm:compact-lie} to the semialgebraic base path
after multiplication by $-i$, and compose with $\Phi_X$ to prove
part~(1).
The same identity identifies the regular values of the two
maps under multiplication by $i$. For a smooth path $d(t)$
as in part~(2), apply Corollary~\ref{cor:compact-smooth} to
$-i\,d(t)$ and compose the resulting lift with $\Phi_X$.
\end{proof}

\subsection{Obstructions in the real case}
Example~\ref{ex:SO2} gives a counterexample to lifting with
arbitrary prescribed endpoints in the setting of Kostant's
linear convexity theorem \cite[Theorem~8.2]{Kostant1973}.
For $G=\SL(2,\R)$ and $K=\SO(2)$, the Cartan decomposition
is $\mathfrak g=\mathfrak{so}(2)\oplus\mathfrak p$, where
$\mathfrak p$ consists of the real symmetric traceless
$2\times2$ matrices. Take $\mathfrak a=\R\Lambda$ with
$\Lambda=\diag(1,-1)$. Orthogonal projection onto
$\mathfrak a$ takes the diagonal, and the map
$k\mapsto\operatorname{pr}_{\mathfrak a}(\Ad(k)\Lambda)$
is precisely the map in Example~\ref{ex:SO2} after identifying
diagonal matrices with their diagonals. Its image is the line
segment $\{s\Lambda:s\in[-1,1]\}$. The fiber over $0$ consists of four
rotations on $K$ and the two matrices
$\pm\begin{pmatrix}0&1\\1&0\end{pmatrix}$ on the orbit.
A lift of the constant path at $0$ stays in this fiber,
so distinct points in the fiber cannot be prescribed as
endpoints on either space.

By the QR example in Section~\ref{sec:qr}, even a constant path at
a regular value of the nonlinear Iwasawa projection for $\SL(2,\R)$
can fail to admit a continuous lift with prescribed endpoints.
Thus the complex hypothesis in Theorem~\ref{thm:complex-iwasawa}
cannot simply be dropped.

\section*{Acknowledgments}
Some of these results were presented at ILAS 2026 at Virginia Tech
in May 2026. The smooth lifting statement presented there assumed
that the segment lay in the relative interior of the Schur--Horn
permutahedron. Example~\ref{ex:counterexample} shows that this
hypothesis is insufficient when both endpoint matrices are prescribed.
The line-segment case of Theorem~\ref{thm:regular-lift} gives the
corrected statement when every point of the segment is a
regular value.

The author is deeply grateful to his Ph.D. supervisor, Professor
Yik-Hoi Au-Yeung, for posing the question that motivated this work
and for his guidance and encouragement. This paper is dedicated to him.

The author also thanks Michael Otto for their 2005 correspondence
on lifting line segments under Kostant's linear projection with
both endpoints prescribed.
Otto raised the question of stabilizer connectedness and drew the
author's attention to Duistermaat's paper relating Kostant's linear
and nonlinear convexity theorems.

\section*{AI Disclosure}
The author used OpenAI ChatGPT-6.2 to assist with organizing
and editing the manuscript, preparing the \LaTeX\ source,
exploring the literature, and suggesting formulations and proofs,
including the semialgebraic lifting argument and the quantitative matrix proof of openness. The author takes
full responsibility for the mathematical content.

\renewcommand{\bibliofont}{\footnotesize\setlength{\baselineskip}{10pt}}

\end{document}